\documentclass[submission,nomarks]{dmtcs-episciences}
\usepackage[utf8]{inputenc}
\usepackage[T1]{fontenc}
\usepackage{amsmath,amssymb,amsthm}
\usepackage{booktabs,array}
\usepackage[round]{natbib}
\usepackage{url}
\hypersetup{colorlinks=true,citecolor=black,linkcolor=black,urlcolor=blue,
  pdftitle={Arithmetic spectra of connected graphs with local incidence constraints},
  pdfauthor={Vicent Ribas Ripoll},
  pdfsubject={Effective semilinearity of connected graph realization spectra},
  pdfkeywords={Degree sequences, connected realizability, semilinear sets,
    Parikh theorem, edge-coloured graphs, chemical composition space, Lean 4}
}
\usepackage[capitalise,noabbrev]{cleveref}

\theoremstyle{plain}
\newtheorem{theorem}{Theorem}[section]

\newtheorem{proposition}[theorem]{Proposition}
\newtheorem{corollary}[theorem]{Corollary}
\theoremstyle{definition}
\newtheorem{definition}[theorem]{Definition}
\newtheorem{example}[theorem]{Example}
\theoremstyle{remark}
\newtheorem{remark}[theorem]{Remark}

\newcommand{\NN}{\mathbb{N}}

\newcommand{\RR}{\mathbb{R}}

\DeclareMathOperator{\cone}{cone}

\author{Vicent Ribas Ripoll}
\title[Arithmetic spectra of connected graphs]
      {Arithmetic spectra of connected graphs\\
       with local incidence constraints}
\affiliation{Eurecat, Centre Tecnol{\`o}gic de Catalunya, Barcelona, Spain}

\begin{document}
\maketitle
\begin{abstract}
We characterize the realization spectra of connected simple graphs subject to
finite local incidence constraints. For arbitrary finite systems of vertex
types, edge colours and admissible incidence profiles, we prove that the set of
realizable profile histograms is effectively semilinear. The proof combines
marked spanning-tree certificates with a protected switching lemma that
eliminates loops and repeated edges while preserving local incidence counts.
Consequently, these spectra have rational generating series, eventually
quasipolynomial counting functions and asymptotic direction sets that are
finite unions of rational polytopes.

As an application, we determine the exact growth exponent of connected bond
compositions for a nineteen-colour chemical alphabet under weighted valence
constraints. The number of realizable compositions with $S$ edges is
$\Theta(S^{16})$, compared with $\Theta(S^{18})$ unrestricted compositions.
Thus, the realizable proportion decays quadratically. The exponent is
established by an independent constructive argument.
The main theorem, including its effective construction, and the chemical
growth exponent and quadratic decay are formalized in Lean~4.
\end{abstract}

\section{Introduction}\label{sec:intro}

A local constraint system prescribes, for each vertex of a graph, which
combinations of incident edge colours are permitted. Such systems are
ubiquitous: valence rules in chemistry, port constraints in network design,
degree-and-neighbour conditions in random graph models. The question we address
is global: which \emph{histograms} --- which vectors recording how many
vertices carry each permitted local configuration --- are achieved by some
\emph{connected} graph?

\subsection*{The theorem}

Our model is deliberately unrestricted. There is a finite set $T$ of vertex
types, a finite set $E$ of edge colours each with a prescribed unordered pair
of endpoint types, and for each type $t$ a finite set $Q_t$ of admissible
incidence vectors indexed by $E$. Graphs are finite, nonempty, undirected and
simple \emph{across all colours}: at most one edge between any pair of
vertices, and no loops. Writing $h_{(t,q)}(G)$ for the number of vertices of
type $t$ with incidence vector $q$, our main result
(\cref{thm:main}) is that
\[
  S_Q \;=\; \bigl\{\, h(G) \;:\; G \text{ connected and admissible} \,\bigr\}
\]
is effectively semilinear. The maximum degree is whatever the finite profile
set forces; no fixed numerical bound such as four is assumed. Positive integer
bond weights with type-specific valence ceilings are the special case
$Q_t = \{q : \sum_e w_e q_e \leq v_t,\ q \text{ supported on colours incident to }t\}$;
exact valences and arbitrary forbidden local combinations are equally covered.

\subsection*{Relation to known results}

\citet{KopczynskiTan15} proved that the spectra of two-variable first-order
logic with counting are semilinear, and that the construction is effective.
Their Corollary~9.1 gives semilinearity of the set of cardinality vectors of
any finite family of unary predicates. Our admissibility conditions are all
expressible in $C^2$ without difficulty: colour symmetry and irreflexivity,
simplicity across colours, endpoint-type legality, and ``the profile of $x$
lies in $Q_t$'' as a finite disjunction over $q \in Q_t$ of conjunctions of
counting quantifiers $\exists^{=k} y\, E_c(x,y)$. We require a nonempty
universe and the vertex types to form a partition. Pinning a unary predicate
$P_{(t,q)}$ to each profile by a universally quantified biconditional, their
corollary yields:

\begin{quote}
\emph{the histogram set of admissible graphs, with connectivity dropped, is
effectively semilinear.}
\end{quote}

\citet{BenediktKostylevTan24} extend the biregular-graph method to
ultimately periodic counting and give existential Presburger descriptions of
achievable cardinality vectors for classes defined by a $1$-type and a
behaviour function.

Connectivity is not expressible in $C^2$. Counting logic with trees and
forests provides a way to express connectedness through a spanning tree
\citep{CharatonikWitkowski16,CharatonikGuskovPrattHartmannWitkowski18}.
The stated satisfiability and complexity results do not by themselves
establish effective semilinearity of the connected histogram spectrum.
Here we give a direct combinatorial proof of that property. We do not
claim priority over possible consequences of the earlier logical constructions.
In particular, \citet[Lemma~3.25]{CharatonikWitkowski16} use model surgery on
a partial chromatic structure to make two designated relations acyclic
while preserving the universe and the set of outgoing edge labels at
each node. This is close in spirit to \cref{thm:switching}, whose purpose is
different: to remove loops and repeated pairs across all colours, preserving
the per-colour incidence counts and an arbitrary protected simple subgraph
under an explicit abundance hypothesis.

A second line of work obtains semilinear spectra from width bounds.
\citet{FischerMakowsky04} prove that many-sorted spectra of sentences of
monadic second-order logic with counting are semilinear on classes of bounded
patch-width, which include classes of bounded tree-width and clique-width;
their proof is non-constructive. \citet{AdlerHarwath18} derive from it that
the sets of neighbourhood histograms of such properties are semilinear on
bounded-degree classes of bounded tree-width, and remark that the realizability
of histograms deserves further study. Bounded degree does not in general give
bounded tree-width or clique-width: already the class of cubic graphs has
unbounded width in both senses. Thus those theorems do not apply to the general
class considered here. The spectrum $S_Q$ is a connected incidence-profile
version of the histogram realizability question: our profiles record
incidences at the centre, rather than the full induced radius-one neighbourhood.

The present paper supplies the connected case by elementary and self-contained
means. The contribution is:
\begin{enumerate}
\item a switching lemma (\cref{thm:switching}) that repairs a multigraph to a
  simple graph while preserving every vertex's per-colour incidence count
  \emph{and} a designated protected subgraph, with an explicit threshold;
\item a finite marked-tree certificate (\cref{sec:arith}) whose Parikh image,
  after a Presburger projection, is exactly $S_Q$ --- equality, not a
  relaxation, with its effective construction formally verified in Lean~4
  (\cref{sec:lean});
\item an explicit chemical corollary (\cref{sec:chem}) whose exponent is proved
  by hand and does not depend on the general theorem, with both the finite-size
  counting bounds and their asymptotic consequences formally verified.
\end{enumerate}

The switching lemma refines a classical device: \citet{Hakimi62} used a
component-merging swap preserving a degree sequence, and the same move recurs
throughout the degree-sequence literature. The addition is the \emph{protected}
subgraph, which lets a spanning tree survive the repair and so delivers
connectivity.

The split into rare and abundant
colours of \cref{sec:marks} has a one-colour precedent in the win--win
argument of \citet{FroeseNichterleinNiedermeier16} for degree-sequence
completion: there, edges are added to an arbitrary input graph --- the
analogue of our protected subgraph --- and an instance with enough additions
is a yes-instance by a factor theorem, while a small one is searched
exhaustively. What is added here is the simultaneous treatment of several
colours coupled by simplicity, and an exact characterization in place of a
kernel.

Two further antecedents bear directly on the method. \citet{CibejLiMiklosNasirSrikanth23} study bounded-degree realizability with prescribed vertex degrees and sums of the degrees of neighbours, using integer programming. Our model instead prescribes arbitrary finite sets of typed colour-incidence profiles and requires connected simple realizations. When the type of a vertex is its degree and the colour of an edge is the pair of degrees of its endpoints, the question treated here meets an established literature: \citet{HansenEtAl17} give necessary and sufficient conditions for a connected simple graph with prescribed numbers $m_{ij}$ of edges joining vertices of degrees $i$ and $j$, and \citet{AmanatidisGreenMihail18} characterize the joint-degree matrices that admit a connected realization by the existence of a suitable tree, which is then completed without losing connectivity --- the same architecture as the tree certificate of \cref{sec:tree}. \citet{EsselsteinWinkler10} decide in polynomial time whether a \emph{set} of vertex-coloured radius-one tree neighbourhoods is the neighbourhood set of a finite connected graph, by a balance system and a spanning-tree argument; multiplicities are not prescribed in their problem. Relative to these, the present theorem allows arbitrary vertex types, several colours on the same pair of types, and exact multiplicities, and states the outcome as a semilinear set. The Parikh-image step also has an arithmetic formulation in terms of production multiplicities and support reachability \citep{VermaSeidlSchwentick05,HagueJezLin24}. Our proof uses a tree automaton followed by Parikh's theorem; the formal implementation computes its Parikh image directly through the arithmetic characterization.

\subsection*{Organisation}

\Cref{sec:model} fixes the model. \Cref{sec:switching} proves the protected
switching lemma. \Cref{sec:arith} proves the main theorem.
\Cref{sec:consequences} derives the arithmetic and geometric consequences.
\Cref{sec:examples} works three explicit spectra, including one where an
aggregate degree count is provably insufficient. \Cref{sec:chem} treats the
chemical alphabet. \Cref{sec:discussion} states the limitations and
\cref{sec:repro} documents the Lean formalization and the independent computational checks.

\section{The model}\label{sec:model}

\begin{definition}\label{def:model}
A \emph{local constraint system} is a triple $(T, E, Q)$ where $T$ is a finite
set of \emph{types}, $E$ is a finite set of \emph{colours}, each $e \in E$
carrying an unordered pair $\{\tau_1(e), \tau_2(e)\}$ of endpoint types
(possibly equal), and $Q = \{(t,q)\}$ assigns to each $t \in T$ a finite set
$Q_t \subseteq \NN^E$ of \emph{profiles}, each supported only on colours
incident to $t$. Write
\[
  \Delta \;=\; \max\bigl\{\, \textstyle\sum_{e} q_e \;:\; (t,q) \in Q \,\bigr\},
\]
with $\Delta = 0$ if $Q$ is empty.
\end{definition}

\begin{definition}\label{def:admissible}
A graph $G$ is \emph{admissible} if it is finite, nonempty, undirected and
simple across all colours --- at most one edge between any two vertices, and no
loops --- each vertex $v$ carries a type $t(v) \in T$, each edge of colour $e$
joins vertices whose types are $\{\tau_1(e), \tau_2(e)\}$, and the incidence
vector $q(v) \in \NN^E$ counting edges of each colour at $v$ satisfies
$q(v) \in Q_{t(v)}$. For $(t,q) \in Q$ put
\[
  h_{(t,q)}(G) \;=\; \#\{\, v \in V(G) \;:\; t(v) = t,\ q(v) = q \,\},
\]
and let $h(G) \in \NN^{Q}$ be the resulting \emph{histogram}.
\end{definition}

Note that the maximum degree of an admissible graph is at most $\Delta$, which
is determined by the finite data and is not an extra hypothesis.

\begin{definition}
A set $S \subseteq \NN^m$ is \emph{linear} if $S = b + \sum_{i=1}^{k}\NN p_i$
for some $b, p_i \in \NN^m$, and \emph{semilinear} if it is a finite union of
linear sets. It is \emph{effectively} semilinear if such a presentation can be
computed from the input. By \citet{GinsburgSpanier66} the semilinear sets are
exactly the Presburger-definable ones.
\end{definition}

\begin{theorem}[Main]\label{thm:main}
For every local constraint system $(T,E,Q)$ the set
\[S_Q = \{h(G) : G \text{ connected admissible}\}\]
is effectively semilinear.
\end{theorem}

Effectiveness here means that a semilinear presentation is computable from the
finite alphabet and profile sets. It carries no claim about the size of that
presentation or about efficient preprocessing; the construction below passes
through a finite tree automaton and an effective Parikh-image construction.

\begin{example}[Weighted valences]\label{ex:valence}
Let each colour $e$ have a positive integer weight $w_e$ (a bond order) and
each type $t$ a ceiling $v_t$. Taking
\[Q_t = \{q \in \NN^E : \sum_e w_e q_e \leq v_t,\ q \text{ supported on colours incident to } t\}\]
 gives a finite profile set, so \cref{thm:main} applies.
Exact valences are the variant with equality.
\end{example}

\section{The protected switching lemma}\label{sec:switching}

Throughout this section a \emph{typed multigraph} may carry loops and repeated
pairs; a loop contributes $2$ to the incidence count of its vertex. An edge
is \emph{legal} when its endpoint types agree with the unordered pair
prescribed by its colour.

\begin{theorem}[Protected switching]\label{thm:switching}
Let $G$ be a finite typed multigraph with incidence degree at most $\Delta$
and with every edge legal, and let
$H \subseteq G$ be a subgraph on the same vertex set (isolated vertices
allowed) that is simple \emph{across all colours} --- at most one edge in
total between any unordered pair of vertices, counting all colours together,
and no loops --- called the \emph{protected} edges. Put
\[
  K \;=\; \begin{cases} 2\Delta(\Delta-1)+1 & \Delta \geq 2,\\
                        1 & \Delta \leq 1. \end{cases}
\]
Suppose every colour has either zero or at least $K$ unprotected edges. Then
$G$ can be transformed into a simple graph $G'$ on the same vertex set, with
the same vertex typing and all edges legal, such that $H \subseteq G'$ and
every vertex has the same incidence count in each colour in $G'$ as in $G$.
\end{theorem}

\begin{proof}
Define the potential
\[
  \Phi(G) \;=\; \#\{\text{loops}\} \;+\;
    \sum_{\{u,v\},\, u \neq v} \max(m_{uv}-1,\,0),
\]
where $m_{uv}$ counts edges of \emph{all} colours between $u$ and $v$. Then
$\Phi(G) = 0$ if and only if $G$ is simple.

Suppose $\Phi(G) > 0$. Some edge is a loop or lies in a repeated pair. Since
$H$ is simple it contains no loop, and a repeated pair cannot consist of two
protected edges; hence we may choose an \emph{unprotected} edge $uv$ of some
colour $c$ which is a loop or lies in a repeated pair.

Let $W = N[u] \cup N[v]$, closed neighbourhoods taken over distinct neighbours
in all colours. If $u \neq v$, the repeated pair consumes at least two
incidences at each of $u$ and $v$, so $u$ has at most $\Delta - 2$ incidences
to vertices other than $v$ and therefore $|N[u]| \leq \Delta$; likewise
$|N[v]| \leq \Delta$. As $\{u,v\} \subseteq N[u] \cap N[v]$ we get
$|W| \leq 2\Delta - 2$. If $u = v$, the loop consumes two incidences at $u$, so
$|N[u]| \leq \Delta - 1$ and $|W| \leq \Delta - 1 \leq 2\Delta-2$.

Every vertex of $W$ has at most $\Delta$ incidences, so at most
$\Delta|W| \leq 2\Delta(\Delta-1) = K-1$ edges meet $W$. Colour $c$ has at
least $K$ unprotected edges, so some unprotected edge $xy$ of colour $c$ has
$x \notin W$ and $y \notin W$. The threshold is exactly what this count needs.
(For $\Delta \leq 1$ neither a loop nor a repeated pair can occur, so
$\Phi = 0$ and there is nothing to prove.)

Orient $uv$ and $xy$ consistently with the endpoint types of $c$, so that $u,x$
carry $\tau_1(c)$ and $v,y$ carry $\tau_2(c)$, and replace the two edges by
$uy$ and $xv$, both of colour $c$. Both replacement edges are legal,
the vertex typing is unchanged, and every vertex keeps its incidence count in
every colour. Since $x,y \notin W = N[u] \cup N[v]$, neither $uy$ nor
$xv$ was already present, and neither is a loop.

It remains to check that $\Phi$ strictly decreases. The unordered pairs
$\{u,y\}$ and $\{x,v\}$ coincide only if $u = v$ and $x = y$: since
$\{u,v\} \cap \{x,y\} = \emptyset$, equality of the two pairs forces
$u = x$ or $u = v$, and the former is excluded, so $u = v$, and then $y = x$.
In that case two loops are replaced by two parallel edges $ux$, and the
potential loses $2$ for the loops and gains $1$, a net decrease of one.
Otherwise the two new pairs are distinct and previously absent, so they create
no defect, while removing the chosen defective edge decreases $\Phi$ by at
least one. Protected edges are never
moved, and the hypothesis on unprotected colour counts is preserved because the
operation only relocates endpoints within colour $c$.

Since $\Phi$ is a nonnegative integer that strictly decreases, the process
terminates at a simple graph containing $H$, with all the asserted
invariants preserved.
\end{proof}

\begin{remark}[On the threshold]\label{rmk:threshold}
The more conservative bound $2\Delta(\Delta+1)+1$ also works and is what a
cruder count of $|W|$ gives. At $\Delta = 4$ the improved threshold is $25$
rather than $41$. We make no optimality claim: the argument only needs
\emph{some} finite threshold depending on $\Delta$ alone, and any such bound
suffices for \cref{thm:main}, since the construction in \cref{sec:arith} treats
colours below the threshold separately. The proof is valid for arbitrarily many
colours, including distinct colours sharing endpoint types.
\end{remark}

\begin{remark}
The switching operation is classical in degree-sequence realization problems,
and the component-merging swap of \citet{Hakimi62} is the same move used for a
different purpose. What \cref{thm:switching} adds is that defects are removed
while preserving \emph{all} per-colour incidence counts and an arbitrary
protected simple subgraph, under an explicit abundance hypothesis. The
hypothesis is not decoration: a bounded-degree multigraphic sequence need not
have a simple realization at all, as $(2,2)$ shows --- realized by a double
edge, but no simple graph on two vertices has a vertex of degree two. It is the
protection of $H$ that allows a spanning tree to be fixed in advance and
survive the repair.
\end{remark}

\section{The arithmetic characterization}\label{sec:arith}

Fix a local constraint system $(T,E,Q)$ and let $K$ be the threshold of
\cref{thm:switching}.

\subsection{Tree certificates}\label{sec:tree}

Let $G$ be a connected admissible graph. Choose a rooted spanning tree $T_0$
and an arbitrary order on the children of each vertex. Decorate each vertex $v$
with:
\begin{itemize}
\item its type $t(v)$;
\item its \emph{tree-incidence} vector $a(v) \in \NN^E$, counting the colours
  of the tree edges at $v$;
\item its \emph{residual-incidence} vector $b(v) = q(v) - a(v)$;
\item the colour of the edge to its parent, or a root flag;
\item a finite set of \emph{endpoint marks}, defined in \cref{sec:marks}.
\end{itemize}
The requirement $a(v) + b(v) \in Q_{t(v)}$ is a condition on the label alone.
The label alphabet is finite, and a label determines the number of children,
which is at most $\Delta$. Parent/child colour compatibility, root flags and
exact tree-incidence counts are all conditions on a vertex together with its
children.

\subsection{Rare and abundant colours}\label{sec:marks}

The difficulty is that the residual edges must be inserted without creating a
loop or a repeated pair, and the switching lemma only repairs colours that have
enough edges to move. We therefore split the colours.

Enumerate all partitions of $E$ into a set $E_{\mathrm{rare}}$ and a set
$E_{\mathrm{ab}}$. For each $e \in E_{\mathrm{rare}}$, enumerate its residual
edge count $r_e \in \{0, 1, \dots, K-1\}$. For each such rare residual edge
introduce two distinct \emph{marks}, one per endpoint, each recording the type
of that endpoint. The total number of marks is at most $2(K-1)|E|$, a constant
depending only on the input.

Enumerate the partitions of the mark set into \emph{blocks}, a block being a
set of marks that are to sit on one and the same vertex. Reject a partition if
\begin{itemize}
\item some rare edge has both of its marks in the same block (this would be a
  loop), or
\item two rare edges join the same unordered pair of blocks (this would be a
  repeated pair, across colours as well as within one).
\end{itemize}
In the certificate each block must occur on exactly one vertex, and each vertex
carries at most one block. A vertex carrying a block must have rare residual
incidences exactly matching the marks in that block, and --- the converse,
which is what makes the bookkeeping complete --- a vertex carrying no block
must have $b_e(v) = 0$ for every rare colour $e$. Without this second
condition a label could declare rare residual incidences that no mark ever
realizes. Finally, require that no parent--child pair is also joined by a
marked rare edge. Together these make
$T_0$ together with all rare residual edges a simple graph.

Each of the finitely many choices --- the partition of $E$, the counts $r_e$,
and the partition into blocks --- gives one \emph{configuration}. The spectrum
is the union over configurations, so it suffices to treat one.

\subsection{A finite tree automaton}\label{sec:automaton}

Fix a configuration. Define a bottom-up tree automaton whose states are pairs
$s = (\lambda, B)$, where $\lambda$ is the label of the root of the subtree and
$B$ is the set of mark blocks occurring in that subtree. A transition
$\lambda(s_1,\dots,s_k) \to s$ with $s_i = (\lambda_i, B_i)$ and
$s = (\lambda, B)$ is permitted exactly when all of the following hold.

\begin{enumerate}
\item \emph{Legality of $\lambda$.} Its type is some $t \in T$, its vectors
  satisfy $a(\lambda) + b(\lambda) \in Q_t$, the types recorded by any marks it
  carries agree with $t$, and its rare residual incidences equal those
  prescribed by its block --- and are zero in every rare colour if it carries
  no block.
\item \emph{Flags.} Each $\lambda_i$ carries a parent-colour flag and not the
  root flag. A parent-colour flag of colour $e$ consumes exactly one incidence
  of colour $e$ at that vertex.
\item \emph{Incidences.} For every colour $e$, the number of children $i$ whose
  parent flag has colour $e$, plus one if $\lambda$ itself carries a
  parent flag of colour $e$, equals $a_e(\lambda)$. The endpoint types of $e$
  must match the types of $\lambda$ and $\lambda_i$ for each such child.
\item \emph{Blocks.} The sets $B_1,\dots,B_k$ are pairwise disjoint and
  disjoint from the block carried by $\lambda$, and $B$ is exactly their union
  together with that block when present.
\item \emph{No duplication.} No marked rare edge joins the block of $\lambda$
  to the block of any $\lambda_i$.
\end{enumerate}

Zero-child transitions are included. For non-root leaves, condition~3
reduces to $a_e(\lambda) = 1$ for the parent colour and $0$ elsewhere. A state
is accepting when $\lambda$ carries the root flag and $B$ is the full block
set; the singleton tree is accepted when its label carries the root flag, no
parent flag, and $a(\lambda) = 0$.

All these conditions are finite and decidable, so the automaton is effectively
constructible. The label component of the state is what makes condition~5
testable: adjacency between a vertex and its children is visible only if the
state remembers the root's own block.

Two induction claims follow, both on the structure of an accepted tree.
First, by condition~4 the block sets of disjoint subtrees are disjoint and $B$
accumulates exactly the blocks used, so at the root every block occurs exactly
once; combined with acceptance, each block sits on exactly one vertex and each
vertex carries at most one block. Second, the accepted tree together with the
rare edges is simple across all colours: the tree itself is simple, two rare
edges cannot join the same block pair by the configuration's rejection rules,
no rare edge has both ends in one block, and condition~5 forbids a rare edge
from duplicating a tree edge.

\subsection{Parikh image}\label{sec:parikh}

For each transition $\lambda(s_1,\dots,s_k) \to s$ introduce a context-free
production
\[
  A_s \;\longrightarrow\; a_\lambda\, A_{s_1} \cdots A_{s_k},
\]
with a fresh start symbol choosing an accepting state, and one terminal
$a_\lambda$ per vertex label. By induction on derivations the generated words
are exactly the preorder serialisations of trees accepted by the automaton. A
tree may admit several derivations, but we count vectors and not derivations,
so ambiguity is irrelevant. By \citet{Parikh66} the set $Y$ of label histograms
of accepted trees is effectively semilinear.

\begin{remark}
One may instead work directly with production multiplicities, using the
characterization of which multisets of productions arise from a derivation
tree: flow equations $Bx = e_{\mathrm{start}}$ together with the condition that
every active left-hand nonterminal is reachable from the start symbol in the
dependency graph of the support, with directed edges from a production's
left-hand nonterminal to each of its right-hand nonterminals whenever that
production has positive multiplicity. For the production-count approach see
\citet{VermaSeidlSchwentick05} and \citet[Lemma~3.3]{HagueJezLin24}.
The Lean formalization implements the flow-and-reachability characterization
directly: for each possible support it checks accessibility, solves the finite
system of integer linear equations with strictly positive active coordinates,
and maps production counts to label counts. The finite union of these
presentations is exactly the required Parikh image. Thus the formal
construction need not invoke a general context-free Parikh theorem as a
black box.
\end{remark}

\subsection{Residual balance and projection}\label{sec:balance}

Let $y$ range over $Y$. The rare residual incidences are already pinned by the
marks. For each abundant colour $e \in E_{\mathrm{ab}}$ with distinct endpoint
types $\tau_1(e) = s \neq t = \tau_2(e)$, impose
\[
  \sum_{\lambda:\, \mathrm{type}(\lambda) = s} b_e(\lambda)\, y_\lambda
  \;=\;
  \sum_{\lambda:\, \mathrm{type}(\lambda) = t} b_e(\lambda)\, y_\lambda
  \;=\; r_e, \qquad r_e \geq K,
\]
and for a homotypic abundant colour with $\tau_1(e) = \tau_2(e) = t$,
\[
  \sum_{\lambda:\, \mathrm{type}(\lambda) = t} b_e(\lambda)\, y_\lambda
  \;=\; 2 r_e, \qquad r_e \geq K .
\]
These are Presburger conditions on $y$ and the auxiliary variables $r_e$.
Finally project onto the histogram coordinates,
\[
  h_{(t,q)} \;=\;
  \sum_{\lambda:\ \mathrm{type}(\lambda) = t,\ a(\lambda)+b(\lambda) = q}
  y_\lambda .
\]
Semilinear sets are effectively closed under intersection with Presburger
conditions, projection, and finite union \citep{GinsburgSpanier66}, so the
union over configurations of the projected sets is an effectively semilinear
set $\widehat{S}$.
For these particular balance conditions the effective implementation uses
a certified solver for finite systems of integer linear equations in
nonnegative unknowns. Abundance is enforced by enumerating the support of
$(r_e)_e$ and translating each positive coordinate by $K$; hence only affine
linear equations, finite unions and linear images of presentations are
needed. The implementation establishes the requisite special case of
Presburger projection, rather than a general quantifier-elimination procedure
(\cref{sec:lean}).

\subsection{Exactness}\label{sec:exact}

\begin{proof}[of \cref{thm:main}]
We show $S_Q = \widehat{S}$.

\emph{Necessity.} Let $G$ be connected and admissible. Choose a rooted spanning
tree, which determines $a(v)$ and $b(v)$ at every vertex. Call a colour rare if
it carries fewer than $K$ non-tree edges and abundant otherwise. Since $G$ is
simple, the non-tree edges of rare colours induce no loop and no repeated pair
and none duplicates a tree edge; assigning one block to each vertex carrying a
rare non-tree endpoint produces a legal configuration. The decorated tree is
accepted by the automaton of that configuration, and the residual balance
equations hold with $r_e$ the number of non-tree edges of colour $e$. Hence
$h(G) \in \widehat{S}$.

\emph{Sufficiency.} Let $h \in \widehat{S}$, witnessed by a configuration and a
label histogram $y \in Y$ satisfying the balance equations. By construction $y$
is the label histogram of some tree $T_0$ accepted by the automaton. Realize
$T_0$ as a rooted tree with the prescribed labels; it is simple and connected
and spans its vertex set. Insert the rare residual edges as dictated by the
marks: the block conditions guarantee that the result $H$ is simple and that
$T_0 \subseteq H$.

For each abundant colour, each vertex $v$ offers $b_e(v)$ residual stubs. The
balance equations say exactly that the stubs of colour $e$ can be paired off
respecting endpoint types: in the heterotypic case the two sides have equal
cardinality $r_e$, and in the homotypic case the number of stubs is even.
Match them arbitrarily. The result is a typed multigraph $G_1$ --- loops and
repeated pairs are permitted at this stage --- in which every vertex has
incidence vector $a(v) + b(v) = q(v) \in Q_{t(v)}$, so the maximum incidence
degree is at most $\Delta$.

Take $H$ as the protected subgraph. Every rare colour has zero unprotected
edges, since its tree edges and its residual edges all lie in $H$; every
abundant colour has $r_e \geq K$ unprotected edges. The hypothesis of
\cref{thm:switching} holds, and applying it yields a simple graph $G'$ with the
same per-colour incidence counts at every vertex, containing $H$ and hence the
spanning tree $T_0$. Therefore $G'$ is connected, admissible, and
$h(G') = h$.

Both inclusions hold, so $S_Q = \widehat{S}$, which was constructed
effectively.
\end{proof}

\begin{remark}
The argument proves an equality of sets, not that a relaxation happens to be
tight. The role of the rare/abundant split is exactly to isolate the colours
too sparse for the switching lemma to repair and to handle them by explicit
bookkeeping, at the cost of a constant number of extra configurations.
\end{remark}

\section{Consequences}\label{sec:consequences}

\begin{corollary}\label{cor:counts}
Let $\nu_t = \sum_q h_{(t,q)}$ be the number of vertices of type $t$ and
$\alpha_e$ the number of edges of colour $e$, so that
$2\alpha_e = \sum_{(t,q)} q_e\, h_{(t,q)}$. The joint spectrum of
$(\nu, \alpha)$ over connected admissible graphs, and each of its projections,
is effectively semilinear.
\end{corollary}

\begin{proof}
Each $\nu_t$ is an integer linear function of $h$. The edge counts are not:
the relation is $2\alpha_e = \sum_{(t,q)} q_e h_{(t,q)}$, so $\alpha_e$ is a
half-integer combination. Instead regard the graph of the relation,
$\{(h,\nu,\alpha) : \nu_t = \sum_q h_{(t,q)},\ 2\alpha_e = \sum_{(t,q)} q_e
h_{(t,q)}\}$, as a Presburger set; intersect it with $S_Q \times \NN^{T} \times
\NN^{E}$ and project onto the last two groups of coordinates. Semilinear sets
are effectively closed under intersection with Presburger conditions and under
projection \citep{GinsburgSpanier66}.
\end{proof}

\begin{corollary}\label{cor:gf}
The characteristic multivariate generating series of $S_Q$, and of each of its
projections, is rational.
\end{corollary}

\begin{proof}
Immediate from semilinearity and the rational-generating-function theory for
Presburger sets \citep{Woods15}. This applies to coordinate projections and, more generally, to images definable in Presburger arithmetic; in every case the series
counts \emph{distinct output vectors}. The image must therefore be formed
before counting, since a vector with several witnesses would otherwise be
counted once per witness.
\end{proof}

\begin{corollary}\label{cor:quasi}
For a projection of $S_Q$ to $\NN^m$, the counting function $R(S) = \#\{\alpha \in \text{projection} :
|\alpha|_1 = S\}$ is eventually quasipolynomial of degree at most $m-1$.
\end{corollary}

\begin{proof}
Specialise \cref{cor:gf} to total degree, for $m \geq 1$ so that the ambient
space is positive-dimensional. The resulting univariate series is rational
with denominator a product of factors $1-z^k$, and a univariate rational series
in that denominator form has eventually quasipolynomial coefficients, with
a period dividing the least common multiple of the $k$ \citep{Woods15}.
The degree bound follows from $R(S) \leq \binom{S+m-1}{m-1}$.
\end{proof}

A global density statement does not follow: the ratio of $R(S)$ to a binomial
has a rational limit within each residue class modulo the period, and a single
limit exists only if those limits agree.

\subsection{Recession cones and asymptotic directions}\label{sec:cones}

Write $S_Q = \bigcup_j \bigl(b_j + \sum_i \NN p_{ji}\bigr)$.

\begin{proposition}\label{prop:directions}
The set of normalized accumulation directions of $S_Q$ along sequences whose
norm tends to infinity is
\[
  \bigcup_j \Bigl\{\, u \in \cone(p_{ji}) \;:\; \|u\|_1 = 1 \,\Bigr\},
\]
omitting the cones of linear sets with no periods. Each piece is a rational
polytope. The union need not be convex.
\end{proposition}

\begin{proof}
Discard every zero period vector from the presentation, which changes no
linear set, and discard every piece left with no periods, which is a single
point contributing no accumulation direction.

Normalize a sequence of witnesses by histogram size and pass to a subsequence
lying in a single linear piece, say $h^{(k)} = b_j + \sum_i n^{(k)}_i p_{ji}$.
The normalized vectors lie in the compact unit simplex, so a convergent
subsequence exists. Every remaining $p_{ji}$ is nonzero, so
$\sum_i n^{(k)}_i = O(\|h^{(k)}\|_1)$; dividing by $\|h^{(k)}\|_1$ and
letting $k \to \infty$, the contribution of the fixed vector $b_j$ vanishes
and the limit is a nonnegative combination of the $p_{ji}$, hence lies in
$\cone(p_{ji})$.

Conversely let $u$ be a rational point of the normalized section of
$\cone(p_{ji})$. The system $u = \sum_i \lambda_i p_{ji}$ with
$\lambda \geq 0$ is a rational linear system possessing a real solution, and
a feasible rational linear system has a rational solution; fix one. Let $L$ be
a positive integer clearing the denominators of the \emph{coefficients}
$\lambda_i$ --- not merely those of the coordinates of $u$ --- so that
$L\lambda_i \in \NN$ for every $i$. Then
\[
  b_j + kLu \;=\; b_j + \sum_i (k L \lambda_i)\, p_{ji}
\]
lies in the linear piece for every $k \in \NN$, and the normalized images
converge to $u$. Rational points are dense in the section, and a diagonal
argument supplies the real directions. Sections of rational cones by
$\|u\|_1 = 1$ are rational polytopes.
\end{proof}

\begin{proposition}\label{prop:growth}
Let $S \subseteq \NN^m$ be semilinear and \emph{infinite}, and let $d$ be the
maximum dimension of its normalized direction polytopes. Then the cumulative
counts $\#\{x \in S : \|x\|_1 \leq N\}$ are $\Theta(N^{d+1})$, and the maximum
degree among the nonzero eventual residue-class quasipolynomials is $d$.
\end{proposition}

\begin{proof}
For a single linear set the growth exponent equals the rank of the span of its
period vectors: independent periods give the lower bound, and a lattice-point
count in a bounded dilate gives the upper bound. Normalizing the cone reduces
the dimension by one. Finite unions preserve the maximum exponent. By the same generating-series argument as in \cref{cor:quasi}, the exact-size counts are eventually quasipolynomial. If the maximum degree of their nonzero residue-class polynomials is $D$, summing over sizes up to $N$ gives $\Theta(N^{D+1})$: each nonzero polynomial has positive leading coefficient. Thus $D=d$.
\end{proof}

Directions alone do not determine densities. Lattice indices, translations,
overlaps between pieces and residue classes all contribute to leading
coefficients, and none of them is visible in the direction set.

\begin{remark}[Viable seeds]\label{rmk:seeds}
A profile may be essential while having limiting frequency zero. Take the
degree-two profiles $\mathsf{P} = (2,0)$, $\mathsf{Q} = (0,2)$,
$\mathsf{R} = (1,1)$ of
\cref{ex:twocolour}. Cycles with histogram $(p,q,2)$ realize directions
converging to every point of the segment between $\mathsf{P}$ and
$\mathsf{Q}$; delete $\mathsf{R}$ from
the alphabet and only the two endpoints remain. The support of a limiting
direction vector is therefore not sufficient information: which affine seeds
$b_j$ exist matters.
\end{remark}

\section{Three explicit spectra}\label{sec:examples}

The first example is a control with a known answer. The second is a complete
multi-colour spectrum in closed form. The third exhibits an obstruction that no
aggregate degree or edge count can see, which is the point.

\subsection{Subcubic control}\label{ex:subcubic}

\begin{proposition}\label{prop:subcubic}
Let $(a,b,c)$ count vertices of degree $1,2,3$ in an uncoloured graph, with
$n = a+b+c \geq 5$. A connected simple realization exists if and only if
\[
  a \leq c + 2 \qquad\text{and}\qquad a + c \ \text{is even}.
\]
\end{proposition}

\begin{proof}
Necessity: $a + c \equiv a + 3c \equiv \sum_v \deg v \pmod 2$ is even by the
handshake lemma, and a connected graph has $m \geq n-1$, which rearranges to
$a \leq c+2$. Sufficiency: the sequence is positive with
$\sum_v \deg v \geq 2(n-1)$, so by the Erd\H{o}s--Gallai conditions \citep{ErdosGallai60} together
with the classical criterion of \citet{Hakimi62} --- a positive graphical
sequence with $\sum_v d_v \geq 2(n-1)$ has a connected realization, the simple
case being made explicit in \citet{McLaughlin15} --- a connected simple
realization exists. It
suffices to check Erd\H{o}s--Gallai at $k = 1,2,3$, the cases $k \geq 4$ being
automatic for degrees at most three. At $k=1$ the right-hand side is $n-1\geq4$. At $k=2$, if at least three vertices have
degree $\geq 2$ the right-hand side is at least $n+1$; otherwise the only
problematic left-hand side $6$ requires two vertices of degree three, and
parity forces an even number of leaves, hence $n \geq 6$. At $k=3$ the
right-hand side is at least $n+3$, and $n=5$ with left-hand side $9$ fails only
if both remaining degrees are $1$, which parity excludes.
\end{proof}

For $n < 5$ the realizable histograms are the nine listed in
\cref{sec:repro}; all of them satisfy the stated criterion, so the criterion is
necessary throughout and sufficient from $n = 5$.

\subsection{Two-colour cycles}\label{ex:twocolour}

\begin{proposition}\label{prop:twocolour}
Let $E = \{\text{red}, \text{blue}\}$ over a single type, with profiles
$\mathsf{P} = (2,0)$, $\mathsf{Q} = (0,2)$, $\mathsf{R} = (1,1)$ ---
sans-serif to keep them apart from the profile assignment $Q$ and the counting
function $R(S)$ of \cref{sec:chem} --- and let $(p,q,r)$ be the corresponding
counts. The connected spectrum is exactly
\[
  \{(p,0,0) : p \geq 3\} \;\cup\; \{(0,q,0) : q \geq 3\} \;\cup\;
  \{(p,q,2s) : s \geq 1,\ p + q + 2s \geq 3\}.
\]
\end{proposition}

\begin{proof}
Every vertex has degree two, so a connected admissible graph is a cycle, and
simplicity forces length at least three. Travelling round the cycle, the
$\mathsf{R}$-vertices are exactly the colour transitions, so $r = 2s$ is
even. If $s = 0$ the cycle is monochromatic, giving the first two families. If
$s \geq 1$ the cycle splits into $s$ red arcs and $s$ blue arcs; the
$\mathsf{P}$- and $\mathsf{Q}$-vertices are the interior vertices of the red
and blue arcs respectively
and may be distributed arbitrarily, subject only to the cycle having length
$p + q + 2s \geq 3$.
\end{proof}

The normalized direction set is the entire two-dimensional simplex. Indeed,
any normalized nonnegative triple can be approximated by integer counts with
$r$ positive and even --- taking $r = 2$ when the limiting $\mathsf{R}$
frequency is zero --- and the spectrum above supplies realizations. Removing
the mixed profile $\mathsf{R}$ from the alphabet reduces the direction set to
the two isolated points $(1,0,0)$ and $(0,1,0)$, since a connected
degree-two graph over $\mathsf{P}$ and $\mathsf{Q}$ alone is a monochromatic
cycle. This illustrates both nonconvexity and the role of vanishing-frequency
connectors, which is the phenomenon of \cref{rmk:seeds}.

\subsection{A capacity obstruction}\label{ex:capacity}

Take the same two colours over one type with profiles
\[
  A = (3,0),\quad B = (1,0),\quad C = (0,1),\quad D = (1,1),
\]
and counts $(a,b,c,d)$. The profile compatibility graph is connected, and
parity and global edge counts are satisfied by many vectors that are
nonetheless unrealizable.

\begin{proposition}\label{prop:capacity}
In a connected admissible graph on more than two vertices, $c \leq d$.
Consequently $(4k, k, 2k, k)$ is not realizable for any $k \geq 1$. For
\emph{even} $k \geq 2$ it nevertheless satisfies both parity conditions and the
edge-count inequality, and is therefore a counterexample to any criterion built
from those alone. For odd $k$ the blue parity $c+d = 3k$ already fails, so the
even restriction is needed for the counterexample and not for the
non-realizability.
\end{proposition}

\begin{proof}
A $C$-vertex has a single incident edge and that edge is blue. The only
profiles with a blue incidence are $C$ and $D$. If a $C$-vertex were joined to
a $C$-vertex, those two would form a component of size two. Hence on more than
two vertices every $C$ is matched to a distinct $D$ by a blue edge, so $c \leq d$.
\end{proof}

\begin{proposition}\label{prop:capacity-exact}
Delete the $C$-vertices and contract the blue $D$--$D$ edges. The resulting
connected red multigraph has degree counts $(b+c,\ (d-c)/2,\ a)$ for degrees
$1,2,3$. If this reduced size is at least five, the histogram $(a,b,c,d)$ is
realizable if and only if
\[
  c \leq d, \qquad d - c \ \text{even}, \qquad a+b+c \ \text{even},
  \qquad b + c \leq a + 2 .
\]
\end{proposition}

\begin{proof}
Necessity. $c \leq d$ is \cref{prop:capacity}, and $d-c$ is even because the
blue edges not used by the $C$--$D$ matching pair up $D$-vertices. For the
other two conditions we argue on the reduced object directly, since the
contraction may create loops or parallel edges and \cref{prop:subcubic}
concerns simple graphs. The reduced red multigraph is connected with
\[
  n' = a + b + c + \tfrac{d-c}{2}
\]
vertices and red degree sum $3a + (b+c) + 2\cdot\tfrac{d-c}{2} = 3a+b+d$.
The handshake lemma makes $3a+b+d$ even, and since $c+d$ is even this is
equivalent to $a+b+c$ being even. Connectedness gives
$m' \geq n'-1$ with $m' = (3a+b+d)/2$, and
\[
  \tfrac{1}{2}(3a+b+d) \;\geq\; a+b+c+\tfrac{d-c}{2}-1
\]
rearranges to $b+c \leq a+2$. Both steps are valid for multigraphs.

Sufficiency. Here, and only here, we use \cref{prop:subcubic}, which applies
once $n' \geq 5$: realize the reduced degree counts $(b+c, (d-c)/2, a)$ by a
connected \emph{simple} red graph. Expand each degree-two vertex into a
$D$--$D$ blue pair, attaching its two incident red edges to the two distinct
endpoints of that pair, and replace $c$ of the degree-one vertices by $D$--$C$
pairs, attaching the single incident red edge to the $D$ end. Each expansion
replaces one vertex by two and distributes the red edges to distinct
endpoints, so no two vertices become doubly joined and the graph stays simple;
every new vertex is reachable through its partner, so it stays connected.
\end{proof}

Reduced sizes below five are genuinely exceptional. Exhaustive enumeration over
every nonzero histogram with at most six vertices finds ten satisfying the four
conditions that are not realizable, namely
\[
  \begin{array}{l}
  (0,0,0,2),\ (1,0,1,1),\ (1,1,0,0),\ (2,0,0,0),\ (2,0,0,2), \\
  (2,0,2,2),\ (2,1,1,1),\ (2,2,0,0),\ (3,0,1,1),\ (3,1,0,0),
  \end{array}
\]
every one of which has reduced size at most four, while every histogram of
reduced size at least five in that range is realizable. A complete finite
description would have to list the finitely many exceptional reduced sizes
explicitly; \cref{thm:main} guarantees that the full spectrum is semilinear
regardless.

\subsection{Asymptotic density of the obstruction}\label{sec:density}

The normalized direction polytope of the realizable set is
\[
  \mathcal{R} = \{a+b+c+d = 1,\ a,b,c,d \geq 0,\ c \leq d,\ b+c \leq a\},
\]
while the formal filter imposing only parity and the edge-count inequality has
polytope $\mathcal{F}$ defined by dropping $c \leq d$.

\begin{proposition}\label{prop:twothirds}
The normalized volume ratio $\mathrm{vol}(\mathcal{R})/\mathrm{vol}(\mathcal{F})$
is $2/3$. The asymptotic excluded fraction relative to the parity-and-edge-count
filter is therefore $1/3$.
\end{proposition}

\begin{proof}
We compute in common lattice coordinates rather than an intrinsic Euclidean
volume. Put $u = a-b-c \geq 0$, a unimodular change of coordinates, and
eliminate $u$ using $a+b+c+d=1$. The formal region becomes, in the coordinates
$(b,c,d)$,
\[
  \mathcal{F}' \;=\; \{\, 2b+2c+d \leq 1,\ b,c,d \geq 0 \,\},
\]
and on the realizable region the further unimodular substitution
$v = d-c \geq 0$ gives, in $(b,c,v)$,
\[
  \mathcal{R}' \;=\; \{\, 2b+3c+v \leq 1,\ b,c,v \geq 0 \,\}.
\]
A simplex $\{\sum_{i=1}^{3} w_i x_i \leq 1,\ x \geq 0\}$ has coordinate volume
$1/(3!\,w_1w_2w_3)$, so $\mathrm{vol}(\mathcal{F}') = 1/(3!\cdot 4)$ and
$\mathrm{vol}(\mathcal{R}') = 1/(3!\cdot 6)$. Both coordinate changes have
determinant one, so the ratio in the original lattice is the same,
\[
  \frac{\mathrm{vol}(\mathcal{R})}{\mathrm{vol}(\mathcal{F})}
  \;=\; \frac{4}{6} \;=\; \frac{2}{3}.
\]
In the original coordinates both regions carry the same two parity conditions,
$3a+b+d$ even and $c+d$ even. At each fixed total size these define the same
nonempty affine lattice coset --- for either parity of the total size --- so
the coset has one common index and the same density in both polytopes, and
does not bias the ratio. Boundary shifts by a constant and the bounded-size
exceptions of \cref{prop:capacity-exact} do not affect leading terms.
\end{proof}

We emphasise that $1/3$ is the excluded fraction \emph{relative to a filter
that already imposes parity and the edge-count bound}, not relative to all
integer vectors.

\section{The chemical composition space}\label{sec:chem}

\subsection*{The question}

A molecular formula records how many atoms of each element a compound
contains. A finer invariant records how many \emph{bonds} of each kind it
contains: so many C--C single bonds, so many C=O double bonds, and so on. Call
such a vector a \emph{bond composition}. It is a natural object: it is what a
mass-balance calculation manipulates, and it is coarse enough to enumerate
while still carrying the chemistry of which pairs of elements are joined and
how strongly.

The question is which bond compositions are \emph{realizable}: given a
prescribed inventory of bonds, is there a single connected structure that uses
exactly those bonds and respects every atom's valence?

Questions of this form have been asked in chemical graph theory.
\citet{Nagamochi09} decides, for a prescribed number of atoms of each label and
of adjacent pairs of each pair of labels, whether a loopless connected
multigraph exists, with or without a prescribed degree at every vertex; the
edge-realizability problem of \citet{HansenEtAl17} cited in the introduction
arose in the same setting. The model below differs in keeping bond order as
part of the colour, in requiring a simple graph, and in leaving the number of
atoms free.

Neither half of that question is idle. Valence is a purely local condition, so
one might expect it to be the only obstruction, and that any inventory
respecting a global count would assemble. It does not. Two separate things go
wrong. Locally, a bond whose order exhausts the valence of both of its
endpoints forms a closed two-atom component and can appear in nothing larger.
Globally --- and this is the harder failure --- an inventory can satisfy every
valence constraint and every counting identity and still admit no
\emph{connected} realization, only a disjoint union of fragments. Connectivity
is not visible atom by atom.

This is exactly a local constraint system in the sense of \cref{sec:model},
with the atom types as vertex types, the bond kinds as edge colours, and the
valence ceilings cutting out a finite profile set for each type. So the
machinery of \cref{thm:main} applies. What we do here, however, is sharper
than invoking it: we determine the growth rate of the realizable compositions
exactly, by an argument that does not depend on the general theorem and can be
checked on its own.

\subsection*{What is measured}

Write $S$ for the number of edges of the graph --- not the total bond order,
and not an assembly index of any kind. Let
\[
  R(S) = \#\left\{\begin{array}{l}
  \text{bond compositions with } S \text{ edges realizable}\\
  \text{by a connected admissible graph}
  \end{array}\right\},
\]
and let $F(S)$ count all formal compositions with $S$ edges, that is, all ways
of distributing $S$ bonds among the available kinds with no constraint at all.
The ratio $R(S)/F(S)$ measures how much of the naively available space survives
the two obstructions above.

The answer, \cref{thm:chem}, is that the two counts differ not by a constant
factor but by two in the degree: $F(S) = \Theta(S^{18})$ while
$R(S) = \Theta(S^{16})$, so the realizable proportion decays like $S^{-2}$ and
vanishes. The upper bound comes from the local obstruction, which removes two
of the nineteen bond kinds outright; the matching lower bound comes from an
explicit family of connected graphs, so the exponent is pinned from both sides
rather than merely bounded.

\subsection*{What is not measured}

$R(S)$ counts compositions, not graphs and not molecules. A composition counted
by $R(S)$ is one for which \emph{some} connected graph exists within the stated
valence ceilings; many non-isomorphic graphs may share a composition, and
nothing here asserts that any of them corresponds to a compound that exists, is
stable, or can be synthesised. The model has no hydrogens, no stereochemistry,
no charge, no aromaticity and no energetics. It is a statement about simple
edge-coloured graph combinatorics under valence ceilings, and the sparsity it
exhibits is therefore an \emph{upper} bound on what chemistry permits: the true
fraction of chemically meaningful compositions can be no greater.

\subsection*{The alphabet}

The alphabet is fixed here as a modelling choice and stated in full, so that
every count below can be checked from the data on this page.

Atom types and weighted valence ceilings:
$\mathrm{C}=4$, $\mathrm{N}=3$, $\mathrm{O}=2$, $\mathrm{S}=2$,
$\mathrm{Cl}=1$. Bond colours, with the bond order as weight:

\begin{center}
\begin{tabular}{lll}
\toprule
single ($w=1$) & double ($w=2$) & triple ($w=3$) \\
\midrule
C--C, C--N, N--N, C--O, C--S & C=C, C=N, N=N, C=O & C$\equiv$C \\
N--O, N--S, O--S, S--S, C--Cl & C=S, N=O, O=S, S=S & \\
\bottomrule
\end{tabular}
\end{center}

There are $10$ single, $8$ double and $1$ triple colour, so $m = 19$ and
$F(S) = \binom{S+18}{18}$. Graphs are simple across colours, connected, and
satisfy the weighted ceilings $\sum_e w_e q_e \leq v_t$ --- ceilings, not exact
valences, so an atom may carry fewer bonds than its maximum.

\begin{theorem}\label{thm:chem}
$R(S) = \Theta(S^{16})$ and $R(S)/F(S) = \Theta(S^{-2})$. The unrealizable
fraction of formal compositions is therefore $1 - \Theta(S^{-2})$.
\end{theorem}

\begin{proof}
\emph{Upper bound.} A bond whose order saturates the valence of both endpoints
forms a whole two-vertex component and so cannot occur in a connected graph
with at least two edges. Checking the nineteen colours against the five
ceilings, exactly two are of this kind: O=S and S=S, each of order two between
atoms of ceiling two. Hence for $S \geq 2$ every realizable composition is
supported on the remaining $17$ colours, so
$R(S) \leq \binom{S+16}{16}$, and
\[
  \frac{R(S)}{F(S)} \;\leq\; \frac{\binom{S+16}{16}}{\binom{S+18}{18}}
  \;=\; \frac{306}{(S+18)(S+17)} .
\]

\emph{Lower bound.} Fix a carbon chain of $L$ vertices. For each of the $16$
allowed colours other than C--C we define a two-vertex fragment carrying that
bond, attached to a fresh chain carbon by a single connector bond, choosing the
attachment endpoint so that it retains a free valence unit:

\begin{center}
\begin{tabular}{@{}>{\raggedright\arraybackslash}p{0.51\linewidth}ll@{}}
\toprule
fragment colour & attachment endpoint & connector \\
\midrule
C--N, C--O, C--S, C--Cl, C=C, C=N, C=O, C=S, C$\equiv$C & C & C--C \\
N--N, N--O, N--S, N=N, N=O & N & C--N \\
O--S & O & C--O \\
S--S & S & C--S \\
\bottomrule
\end{tabular}
\end{center}

Each attachment endpoint has at least one free valence unit after its fragment
bond, and a chain carbon carries at most two chain bonds plus one connector, so
all ceilings hold. Fragments use fresh vertices, so the graph is simple and
connected.

For fragment colour $i$ write $g_i = e_i + e_{\mathrm{conn}(i)}$. Order the
coordinates C--C, C--N, C--O, C--S and then the remaining colours. Every
connector lies strictly before its own fragment colour, so the matrix with rows
$e_{\mathrm{CC}}, g_1, \dots, g_{16}$ is lower triangular with unit diagonal
and therefore unimodular; in particular these $17$ vectors are linearly
independent.

Given $k_i \geq 0$ with
$\kappa = \sum_i k_i \leq \lfloor (S+1)/3 \rfloor$, take $L = S + 1 - 2\kappa$
(we write $\kappa$, not $K$, which is the switching threshold of
\cref{sec:switching}). Distinct chain attachment positions require
$L \geq \kappa$, which is exactly $3\kappa \leq S+1$, and a nonempty chain
requires $L \geq 1$, which for $S \geq 2$ follows from the first. The graph
then has $(L-1) + 2\kappa = S$ edges. Its composition is
\[
  (S - 2\kappa)\, e_{\mathrm{CC}} \;+\; \sum_i k_i g_i
  \;=\; S\,e_{\mathrm{CC}} \;+\; \sum_i k_i\,(g_i - 2 e_{\mathrm{CC}}).
\]
If $\sum_i c_i (g_i - 2e_{\mathrm{CC}}) = 0$ then
$\sum_i c_i g_i - 2(\sum_i c_i) e_{\mathrm{CC}} = 0$, and independence of
$\{e_{\mathrm{CC}}, g_1,\dots,g_{16}\}$ forces every $c_i = 0$. So the map
$k \mapsto$ composition is injective at fixed $S$, giving for $S \geq 2$
\[
  \binom{\lfloor (S+1)/3\rfloor + 16}{16} \;\leq\; R(S)
  \;\leq\; \binom{S+16}{16},
\]
and the left-hand side is $\Omega(S^{16})$. Combining the two bounds gives
$R(S) = \Theta(S^{16})$, and since $F(S) = \Theta(S^{18})$ the ratio is
$\Theta(S^{-2})$.
\end{proof}

\begin{corollary}\label{cor:chemquasi}
$R(S)$ is eventually quasipolynomial, and every residue-class polynomial has
degree exactly $16$ with positive leading coefficient.
\end{corollary}

\begin{proof}
Quasipolynomiality is \cref{cor:quasi}. The lower bound of \cref{thm:chem}
holds for every sufficiently large $S$, hence in every residue class, which
pins the degree and the sign of the leading coefficient.
\end{proof}

The exact coefficients and the period are not determined here, and computing
them for this alphabet is a substantial separate computation that the exponent
does not require.

\begin{remark}[Cut inequalities]
For a proper subset $W$ of present profiles, contracting everything outside $W$
shows that the number of edges incident to $W$ is at least $\sum_{q \in W} h_q$,
and globally that the edge count is at least the vertex count minus one. These
inequalities are necessary. We do not prove them sufficient and do not assume
it anywhere; \cref{thm:main} does not depend on any such description.
\end{remark}

\section{Discussion and limitations}\label{sec:discussion}

The theorem characterizes realizable histograms rather than isomorphism classes of graphs; the fibres over a histogram may be large.
Effectiveness does not mean practicality: the automaton of
\cref{sec:automaton} tracks subsets of the mark blocks, the number of
configurations in \cref{sec:marks} grows quickly with the threshold $K$, and we
claim no compact intrinsic description of $S_Q$ by cuts or by any other
polynomially sized certificate. For a fixed system, membership of a query given
in binary can be decided in polynomial time by quantifier elimination on the
precomputed Presburger description, but this is not a uniform bound and says
nothing about the cost of the preprocessing.

We claim no normality or saturation property for the associated semigroups, no
optimality for the switching threshold, and no enumeration of realizing graphs.

The chemical application concerns
simple edge-coloured graph combinatorics under valence ceilings, with no hydrogens, no
stereochemistry, no charge, no aromaticity, no stability and no synthetic
accessibility. A composition counted by $R(S)$ is a composition for which
\emph{some} connected graph exists within those ceilings, which is a far weaker
statement than the existence of a molecule.

The tree automaton, Parikh-image construction and residual balance
projection have executable, formally verified implementations in Lean.
This is a correctness guarantee, not a practical complexity bound or a
claim that the presentation for the full chemical alphabet has been
computed. The independent Python checks cover graph reconstruction and
the explicit examples.

\section{Formal and computational verification}\label{sec:repro}

\subsection{Lean formalization}\label{sec:lean}

The formal development uses Lean~4 \citep{deMouraUllrich21} and its
mathematical library \citep{MathlibCommunity20}, both at version
\texttt{v4.14.0}. It represents finite
local constraint systems, multigraphs, incidence histograms and
semilinear presentations directly. The mathematical statements and
executable constructions are separated: \texttt{MainTheorem.lean}
proves the existential semilinearity statement, while the
\texttt{Effective*} modules construct the presentation and establish
its equality with the same spectrum.

The certificate encoding uses separate incidence vectors for tree,
rare-residual and abundant-residual edges (their sum is the original
profile). Rare configurations use finite edge slots with two endpoint
marks per active slot and a representative map encoding the blocks of
\cref{sec:marks}. A state records the set of marks occurring in its
subtree, rather than the set of blocks; label compatibility ensures
that the full block is present whenever one of its marks is used.
Colours not carrying rare edges may have zero or at least $K$ residual
edges. Zero residual count can equivalently be assigned to the rare side
in the presentation of \cref{sec:marks}. The proof of
\texttt{realizable\_iff\_accepted} establishes the equivalence with
connected realizability for this encoding.

For the effective construction, the input is a local constraint system
\texttt{L} together with \texttt{D : LCSLists L}, which supplies explicit,
complete lists of its types and colours. The admissible profile sets are
part of \texttt{L}. The degree bound, threshold, local alphabet, rare
configurations, states and productions are all computed from these data;
none is supplied as an externally computed certificate.
\Cref{tab:lean} gives the correspondence with the mathematical statements.

\begin{table}[htbp]
\centering
\small
\setlength{\tabcolsep}{4pt}
\renewcommand{\arraystretch}{1.15}
\begin{tabular}{@{}>{\raggedright\arraybackslash}p{0.21\linewidth}
  >{\raggedright\arraybackslash}p{0.74\linewidth}@{}}
\toprule
Manuscript & Lean module and principal declaration \\
\midrule
\Cref{sec:model} &
\texttt{Basic.lean}: \texttt{LCS}, \texttt{spectrum}; 
\texttt{Semilinear.lean}: \texttt{IsSemilinear} \\
\Cref{thm:switching} &
\texttt{Switching.lean}: \texttt{protected\_switching} \\
\Cref{sec:tree} &
\texttt{Certificate.lean}: \texttt{realizable\_iff\_certificate} \\
\Cref{sec:marks,sec:automaton} &
\texttt{CertificateEncoding.lean}, \texttt{TreeAutomata.lean}:
\texttt{certificateGrammar}; 
\texttt{EffectiveFinite.lean}, \texttt{EffectiveSpectrum.lean}:
\texttt{productions}, \texttt{computeAccepted\_correct} \\
\Cref{sec:parikh} &
\texttt{Parikh.lean}: \texttt{productionHistogram\_iff};
\texttt{EffectiveGrammar.lean}:\newline
\texttt{computeLabelHistograms\_correct} \\
\Cref{sec:balance} &
\texttt{EffectiveDiophantine.lean}: \texttt{solveRow\_correct};
\texttt{EffectiveSystems.lean}: \texttt{solveSystem\_correct};
\texttt{EffectiveBalances.lean}: \texttt{computeBalanced\_correct} \\
\Cref{sec:exact} &
\texttt{CertificateEncoding.lean}: \texttt{realizable\_iff\_accepted} \\
\Cref{thm:main} &
\texttt{MainTheorem.lean}: \texttt{spectrum\_semilinear};
\texttt{EffectiveSpectrum.lean}: \texttt{computeSpectrum\_correct} \\
\Cref{thm:chem} &
\texttt{Chemistry.lean}: \texttt{R\_bounds}, \texttt{ratio\_identity};
\texttt{R\_isTheta}, \texttt{F\_isTheta}, \texttt{ratio\_isTheta} \\
\bottomrule
\end{tabular}
\caption{Correspondence between the manuscript and the formal development.
Declarations are given by their unqualified names.}
\label{tab:lean}
\end{table}

In \texttt{EffectiveSpectrum.lean}, the end-to-end theorem reads:
\begin{quote}
\small\ttfamily
theorem computeSpectrum\_correct :\\
\phantom{xx}denote D.computeSpectrum = spectrum L
\end{quote}
where \texttt{computeSpectrum} is an executable definition returning a
finite list of linear presentations and \texttt{denote} interprets
that list as a set. The equality proves soundness and completeness
simultaneously. The theorem \texttt{computeSpectrumIndexed\_correct}
gives the corresponding equality in explicitly indexed profile coordinates;
\texttt{exportSpectrum} returns ordinary lists of natural-number bases and
period vectors in this coordinate order. The axiom audits of the
end-to-end correctness theorems report only \texttt{propext},
\texttt{Classical.choice} and \texttt{Quot.sound}, with no
\texttt{sorryAx}. Classical reasoning in the correctness proofs does
not supply the computed presentation.

For the chemical application, \texttt{R\_bounds} verifies the two
binomial-coefficient bounds for every $S\geq2$, and
\texttt{ratio\_identity} verifies the integer identity underlying the ratio
bound. The theorems \texttt{R\_power\_bounds} and \texttt{F\_power\_bounds}
give explicit two-sided polynomial bounds for $S\geq18$. The declarations
\texttt{R\_isTheta}, \texttt{F\_isTheta} and \texttt{ratio\_isTheta} then
establish, in Mathlib's standard \texttt{Asymptotics.IsTheta} relation
along the filter \texttt{atTop} on $\NN$ (after coercion to $\RR$),
\[
  R(S)=\Theta(S^{16}),\qquad F(S)=\Theta(S^{18}),\qquad
  \frac{R(S)}{F(S)}=\Theta(S^{-2}).
\]
The comparison function in the last theorem is $1/S^2$. The axiom audits
of these theorems likewise report no \texttt{sorryAx}; their dependencies
are among \texttt{propext}, \texttt{Classical.choice} and
\texttt{Quot.sound}. Thus the asymptotic assertions of
\cref{thm:chem} follow from machine-checked results. We do not claim a
formalization of the general generating-function and quasipolynomial
consequences of \cref{sec:consequences}, the explicit spectra of
\cref{sec:examples}, or the quasipolynomial statement of
\cref{cor:chemquasi}.

\paragraph{Reproducibility.}
The reference revision of the formal development is the Git tag
\href{https://github.com/graonet/connected-spectra/tree/lean-verified-2026-12-16}
{\texttt{lean-verified-\allowbreak 2026-12-16}} in the repository linked below.
The toolchain is \texttt{leanprover/\allowbreak lean4:\allowbreak v4.14.0}
(Lean commit \texttt{410fab728470}). The Mathlib version is
\texttt{v4.14.0}, pinned to commit
\begin{center}
\href{https://github.com/leanprover-community/mathlib4/commit/4bbdccd9c5f862bf90ff12f0a9e2c8be032b9a84}
{\texttt{4bbdccd9c5f862bf90ff12f0a9e2c8be032b9a84}}.
\end{center}
To check the formal development, run \texttt{lake build} from the Lean
project directory with the pinned toolchain and dependency manifest.
The relevant source files include \texttt{\#print axioms} commands for
auditing the principal correctness and asymptotic theorems.

\subsection{Independent Python checks}\label{sec:python}

The independent computational checks reported here are reproduced by
scripts in the repository.
The constructions are checked against a brute-force oracle that enumerates
graphs directly and implements none of the machinery under test; the one
routine it shares with the certificate builder is the admissibility check,
which is flagged below where it matters. Running
\begin{center}
\texttt{bash run\_all.sh}
\end{center}
regenerates the logs; it is a bash script and must be invoked with
\texttt{bash}. The environment used was Python 3.10.12 with
\texttt{sympy}~1.14 and \texttt{numpy}~1.26; no other dependency is required.
The code, data and logs are at
\begin{center}
\url{https://github.com/graonet/connected-spectra}
\end{center}
The Python experiments reported below correspond to release \texttt{v1.0}.
They are distinct from the formal correctness proofs of \cref{sec:lean}.
The checks are:

\begin{itemize}
\item \textbf{Exact spectra.} \Cref{prop:subcubic} and
  \cref{prop:twocolour} are verified in both directions against exhaustive
  enumeration of labelled graphs, up to seven and six vertices respectively.
  The nine realizable subcubic histograms with $n<5$ are
  $(0,0,4)$, $(0,2,2)$, $(0,3,0)$, $(0,4,0)$, $(1,2,1)$, $(2,0,0)$, $(2,1,0)$,
  $(2,2,0)$, $(3,0,1)$.
\item \textbf{Capacity obstruction.} The four conditions of
  \cref{prop:capacity-exact} hold for every enumerated histogram on more than
  two vertices; on at most two vertices the three conditions other than
  $c \leq d$ still hold, and $(0,0,2,0)$ --- two vertices joined by a blue
  edge --- is the only enumerated violation of $c \leq d$, consistent with the
  hypothesis of \cref{prop:capacity}. The ten exceptions listed in
  \cref{ex:capacity} are exactly the histograms meeting the four conditions but
  not realizable in that range; all have reduced size at most four, and every
  histogram of reduced size at least five in range is realizable. The family
  $(4k,k,2k,k)$ lies far beyond enumeration, so its non-realizability is tested
  as the composition of two testable facts: that $c \leq d$ is necessary on
  more than two vertices, and that the family violates $c \leq d$ for every
  $k \leq 39$ while passing both parities and the edge-count bound exactly when
  $k$ is even.
\item \textbf{Switching lemma.} Randomized stress tests over two seeds ran
  $697$ typed instances with $3\,759$ swaps, $\Delta$ ranging over $2$ to $8$
  and one to three colours; a further $303$ attempted instances were discarded
  because the random builder could not meet the abundance hypothesis within its
  capacity budget, and are counted rather than dropped silently. In every
  instance the result was simple, every protected edge was unmoved, every
  vertex's per-colour incidence count was preserved, and every edge still ran
  from its first endpoint type to its second --- the last check exercising the
  orientation step of the proof. Targeted cases cover two loops of the same
  colour (the only case in which the two new pairs coincide), cross-colour
  parallel pairs, a protected edge duplicated by an unprotected one, exactly
  $K$ unprotected edges on instances whose maximum incidence degree really is
  $\Delta$ for $\Delta = 2,3,4$, and $\Delta \leq 1$.
\item \textbf{Certificate against oracle.} For six local constraint systems ---
  including heterotypic colours, two distinct colours with identical endpoint
  types, and a zero-degree profile --- the constructive route of
  \cref{sec:exact} (tree, stub matching, switching) produces a witness for
  every histogram found by direct enumeration, for all graphs up to five
  vertices. The oracle enumerates \emph{labelled} graphs --- every assignment
  of colours to the $\binom{n}{2}$ vertex pairs and every typing, for each
  $n \leq 5$ --- and collects the set of histograms, so no isomorphism
  reduction is performed or needed. The numbers of distinct connected
  histograms found, by system, are $18$, $12$, $7$, $7$, $39$ and $8$, and the
  certificate matches each. This is the completeness direction and it is the informative one.
  Soundness holds by construction rather than by test: the builder returns a
  witness only after checking it against the enumeration model's own
  admissibility routine, so it cannot report a histogram the oracle rejects.
  The oracle enumerates graphs and knows nothing of trees, switching or Parikh;
  it is independent of the construction in everything except that shared final
  check.
\item \textbf{Chemistry.} The alphabet is checked to have $19$ colours with the
  stated order distribution; O=S and S=S are confirmed to be the only colours
  saturating both endpoints; every fragment is checked against its valence
  ceilings; the $17 \times 17$ generator matrix is confirmed unimodular by
  exact symbolic computation; $192$ explicitly constructed graphs are verified
  simple, connected, within valence, with exactly $S$ edges and the predicted
  composition, with every one of the sixteen fragments --- including the triple
  bond and all six non-excluded doubles, where the valence budget is tightest
  --- actually appearing; the sixteen fragments split as nine single, six
  double and one triple, the eight doubles of the alphabet less the two
  forbidden ones; the improved bound $\kappa \leq \lfloor (S+1)/3 \rfloor$ is
  checked to be feasible with $\kappa+1$ infeasible for every $S$ from $2$ to
  $499$, with graphs built at the boundary value of $\kappa$; and the growth
  exponents $16$, $16$, $18$ are confirmed against their first-order
  finite-size corrections.
\item \textbf{Density.} \Cref{prop:twothirds} is confirmed by three routes:
  the unimodular substitution, with the slice weights derived symbolically from
  the polytope definitions rather than written down; direct lattice-point
  counting under the parity constraints, the ratio reaching $0.6698$ at total
  size $640$ against the predicted $2/3$; and the same count with parity
  dropped, which converges to the same limit. The parity cosets are separately
  verified to have equal density on both polytopes.
\item \textbf{Scope of the Python checks.} The certificate tests exercise
  the \emph{constructive} content of \cref{sec:exact} --- the tree, the stub
  matching and the switching --- by searching for a decorated tree directly.
  The Python suite does not independently implement the tree automaton,
  Parikh-image construction or residual balance projection. Those components
  are instead implemented and formally verified in Lean (\cref{sec:lean}).
\end{itemize}

The earlier randomized switching figures and small-graph tables reported in
preparatory notes for this work were not carried over; the Python results
reported in this subsection were recomputed.

\section*{AI Disclosure}

We used ChatGPT (OpenAI) and Claude (Anthropic) to assist with the editing of the manuscript, the
drafting of proofs and the preparation of the Lean formalization. The tools
materially affected all sections: the text of
\cref{sec:intro,sec:model,sec:switching,sec:arith,sec:consequences,sec:examples,sec:chem,sec:discussion,sec:repro}
was edited with their assistance, drafts of the proofs in
\cref{sec:switching,sec:arith,sec:consequences,sec:examples,sec:chem} were
produced with them, and they assisted in preparing the formal development
described in \cref{sec:lean}. The author reviewed the mathematical arguments,
verified the references, and checked the Lean formalization. The manuscript's
relationship to prior work was critically assessed, and the author takes
responsibility for its content.

\bibliographystyle{abbrvnat}
\bibliography{connected_spectra}

@inproceedings{AdlerHarwath18,
  author = {Isolde Adler and Frederik Harwath},
  title = {Property testing for bounded degree databases},
  booktitle = {35th Symposium on Theoretical Aspects of Computer Science (STACS 2018)},
  series = {LIPIcs}, volume = {96}, pages = {6:1--6:14}, year = {2018},
  doi = {10.4230/LIPIcs.STACS.2018.6}}

@article{AmanatidisGreenMihail18,
  author = {Georgios Amanatidis and Bradley Green and Milena Mihail},
  title = {Connected realizations of joint-degree matrices},
  journal = {Discrete Applied Mathematics}, volume = {250}, pages = {65--74}, year = {2018},
  doi = {10.1016/j.dam.2018.04.010}}

@article{BenediktKostylevTan24,
  author = {Michael Benedikt and Egor V. Kostylev and Tony Tan},
  title = {Two variable logic with ultimately periodic counting},
  journal = {SIAM Journal on Computing}, volume = {53}, number = {4}, pages = {884--968}, year = {2024},
  doi = {10.1137/22M1504792}}

@inproceedings{CharatonikGuskovPrattHartmannWitkowski18,
  author = {Witold Charatonik and Yegor Guskov and Ian Pratt-Hartmann and Piotr Witkowski},
  title = {Two-variable first-order logic with counting in forests},
  booktitle = {LPAR-22}, series = {EPiC Series in Computing}, volume = {57},
  pages = {214--232}, year = {2018}, doi = {10.29007/24fm}}

@article{CharatonikWitkowski16,
  author = {Witold Charatonik and Piotr Witkowski},
  title = {Two-variable logic with counting and trees},
  journal = {ACM Transactions on Computational Logic}, volume = {17}, number = {4},
  pages = {31:1--31:27}, year = {2016}, doi = {10.1145/2983622}}

@article{CibejLiMiklosNasirSrikanth23,
  author = {Uro{\v s} {\v C}ibej and Aaron Li and Istv{\'a}n Mikl{\'o}s and Sohaib Nasir and Varun Srikanth},
  title = {Constructing bounded degree graphs with prescribed degree and neighbor degree sequences},
  journal = {Discrete Applied Mathematics}, volume = {332}, pages = {47--61}, year = {2023},
  doi = {10.1016/j.dam.2023.02.004}}

@inproceedings{deMouraUllrich21,
  author = {de Moura, Leonardo and Sebastian Ullrich},
  title = {The {L}ean 4 theorem prover and programming language},
  booktitle = {Automated Deduction -- CADE 28}, series = {LNCS}, volume = {12699},
  pages = {625--635}, publisher = {Springer}, year = {2021},
  doi = {10.1007/978-3-030-79876-5_37}}

@article{ErdosGallai60,
  author = {Paul Erd{\H o}s and Tibor Gallai},
  title = {Gr{\'a}fok el{\H o}{\'\i}rt fok{\'u} pontokkal},
  journal = {Matematikai Lapok}, volume = {11}, pages = {264--274}, year = {1960},
  url = {https://www.renyi.hu/~p_erdos/1961-05.pdf}}

@article{EsselsteinWinkler10,
  author = {Rachel M. Esselstein and Peter Winkler},
  title = {Building graphs from colored trees},
  journal = {The Electronic Journal of Combinatorics}, volume = {17}, pages = {R161}, year = {2010},
  doi = {10.37236/433}}

@article{FischerMakowsky04,
  author = {Eldar Fischer and Johann A. Makowsky},
  title = {On spectra of sentences of monadic second order logic with counting},
  journal = {The Journal of Symbolic Logic}, volume = {69}, number = {3}, pages = {617--640}, year = {2004},
  doi = {10.2178/jsl/1096901758}}

@article{FroeseNichterleinNiedermeier16,
  author = {Vincent Froese and Andr{\'e} Nichterlein and Rolf Niedermeier},
  title = {Win-win kernelization for degree sequence completion problems},
  journal = {Journal of Computer and System Sciences}, volume = {82}, number = {6},
  pages = {1100--1111}, year = {2016}, doi = {10.1016/j.jcss.2016.03.009}}

@article{GinsburgSpanier66,
  author = {Seymour Ginsburg and Edwin H. Spanier},
  title = {Semigroups, {P}resburger formulas, and languages},
  journal = {Pacific Journal of Mathematics}, volume = {16}, number = {2}, pages = {285--296}, year = {1966},
  doi = {10.2140/pjm.1966.16.285}}

@article{HagueJezLin24,
  author = {Matthew Hague and Artur Je{\.z} and Anthony W. Lin},
  title = {Parikh's theorem made symbolic},
  journal = {Proceedings of the ACM on Programming Languages}, volume = {8}, number = {POPL},
  pages = {1945--1977}, year = {2024}, doi = {10.1145/3632907}}

@article{Hakimi62,
  author = {S. Louis Hakimi},
  title = {On realizability of a set of integers as degrees of the vertices of a linear graph. {I}},
  journal = {Journal of the Society for Industrial and Applied Mathematics}, volume = {10}, number = {3},
  pages = {496--506}, year = {1962}, doi = {10.1137/0110037}}

@article{HansenEtAl17,
  author = {Pierre Hansen and Alain Hertz and Cherif Sellal and Damir Vuki{\v c}evi{\'c} and Mustapha Aouchiche and Gilles Caporossi},
  title = {Edge realizability of connected simple graphs},
  journal = {MATCH Communications in Mathematical and in Computer Chemistry}, volume = {78}, number = {3},
  pages = {689--712}, year = {2017},
  url = {https://match.pmf.kg.ac.rs/electronic_versions/Match78/n3/match78n3_689-712.pdf},
  note = {Earlier version: G.~Caporossi, P.~Hansen and D.~Vuki{\v c}evi{\'c}, Les Cahiers du GERAD G-2008-62, 2008}}

@article{KopczynskiTan15,
  author = {Eryk Kopczy{\'n}ski and Tony Tan},
  title = {Regular graphs and the spectra of two-variable logic with counting},
  journal = {SIAM Journal on Computing}, volume = {44}, number = {3}, pages = {786--818}, year = {2015},
  doi = {10.1137/130943625}}

@inproceedings{MathlibCommunity20,
  author = {{The mathlib Community}},
  title = {The {L}ean mathematical library},
  booktitle = {Proceedings of the 9th ACM SIGPLAN International Conference on Certified Programs and Proofs (CPP 2020)},
  pages = {367--381}, publisher = {ACM}, year = {2020}, doi = {10.1145/3372885.3373824}}

@misc{McLaughlin15,
  author = {Jonathan McLaughlin},
  title = {On connected degree sequences},
  howpublished = {arXiv:1511.09321}, year = {2015}, url = {https://arxiv.org/abs/1511.09321}}

@article{Nagamochi09,
  author = {Hiroshi Nagamochi},
  title = {A detachment algorithm for inferring a graph from path frequency},
  journal = {Algorithmica}, volume = {53}, number = {2}, pages = {207--224}, year = {2009},
  doi = {10.1007/s00453-008-9184-0}}

@article{Parikh66,
  author = {Rohit J. Parikh},
  title = {On context-free languages},
  journal = {Journal of the ACM}, volume = {13}, number = {4}, pages = {570--581}, year = {1966},
  doi = {10.1145/321356.321364}}

@inproceedings{VermaSeidlSchwentick05,
  author = {Kumar Neeraj Verma and Helmut Seidl and Thomas Schwentick},
  title = {On the complexity of equational {H}orn clauses},
  booktitle = {Automated Deduction -- CADE-20}, series = {LNCS}, volume = {3632},
  pages = {337--352}, publisher = {Springer}, year = {2005}, doi = {10.1007/11532231_25}}

@article{Woods15,
  author = {Kevin Woods},
  title = {Presburger arithmetic, rational generating functions, and quasi-polynomials},
  journal = {The Journal of Symbolic Logic}, volume = {80}, number = {2}, pages = {433--449}, year = {2015},
  doi = {10.1017/jsl.2015.4}}

\end{document}